\documentclass[11pt,reqno,oneside]{amsart}
\usepackage[a4paper,textwidth=156mm,textheight=242mm,centering]{geometry}
\usepackage{amsmath,amssymb}
\usepackage[hidelinks]{hyperref}
\hypersetup{pdftitle={High moments of character sums and zeta sums with multiplicative weights}}
\newtheorem{theorem}{Theorem}[section]
\newtheorem{proposition}[theorem]{Proposition}
\newtheorem{lemma}[theorem]{Lemma}
\newtheorem{corollary}[theorem]{Corollary}
\numberwithin{equation}{section}
\newcommand{\M}{\mathcal M}
\newcommand{\D}{\mathcal D}
\newcommand{\B}{\mathcal B}
\newcommand{\X}{\mathcal X}
\newcommand{\C}{\mathbb C}
\newcommand{\N}{\mathbb N}
\newcommand{\R}{\mathbb R}
\newcommand{\one}{\mathbf 1}
\newcommand{\normq}[1]{\left\|#1\right\|_{2k,q}}
\newcommand{\normT}[1]{\left\|#1\right\|_{2k,T}}
\newcommand{\Zmom}{\mathcal Z}
\newcommand{\wgt}{\ell}
\title[Weighted character sums and zeta sums]{High moments of character sums and zeta sums\\ with multiplicative weights}
\author{Zikang Dong}

\author{Weijia Wang}
\author{Hao Zhang}
\author{Shengbo Zhao}
\address[Zikang Dong]{School of Mathematical Sciences, Soochow University,
 Suzhou 215006, P. R. China}

\address[Weijia Wang]{School of Mathematics, Shandong University, Jinan 250100, P. R. China}
\address[Hao Zhang]{School of Mathematics, Hunan University, Changsha
 410082, P. R. China}
\address[Shengbo Zhao]{School of Mathematical Sciences, Key Laboratory of
 Intelligent Computing and Applications (Tongji University), Ministry of
 Education, Tongji University, Shanghai 200092, China}
\email{zikangdong@gmail.com}

\email{weijiawang@amss.ac.cn}
\email{zhanghaomath@hnu.edu.cn}
\email{shengbozhao@hotmail.com}
\date{}
\subjclass[2020]{Primary 11L40. Secondary 11N37, 11M06.}
\keywords{Dirichlet character sums, zeta sums, high moments, multiplicative functions}
\begin{document}
\begin{abstract}
We investigate high moments of character sums and zeta sums with
multiplicative weights. Under suitable hypotheses, we establish sharp
upper bounds depending on the length of the sums. We also obtain
unconditional lower bounds beyond the square-root length. Analogous
results are established for weighted quadratic character sums.
\end{abstract}
\maketitle

\section{Introduction}

Let \(q\) be an odd prime, let \(\chi_0\) denote the principal
character modulo \(q\), and put
\begin{equation}\label{eq:moment}
 \M_{2k}(f;q,x)=\frac{1}{q-1}
 \sum_{\substack{\chi\bmod q\\\chi\ne\chi_0}}
 \left|\sum_{n\le x} f(n)\chi(n)\right|^{2k}.
\end{equation}
For the continuous family we use the dyadic mean
\begin{equation}\label{eq:zdef}
 \Zmom_{2k}(f;T,x)=\frac1T\int_T^{2T}
 \left|\sum_{n\le x}f(n)n^{-it}\right|^{2k}\,dt
 \qquad(T\ge3).
\end{equation}
For \(Q\ge2\) and \(1\le y\le Q\), write
\[
 H_Q(y)=\log\!\left(2\min\left\{y,\frac Qy\right\}\right),
 \qquad a=\frac{(k-1)^2}{2k},\qquad \wgt(y)=1+\log y.
\]
Under the Generalized Riemann Hypothesis for Dirichlet \(L\)-functions
(GRH), Szab\'o \cite[Theorem~3]{SzaboUpper} proved that for each fixed
real \(k>2\),
\begin{equation}\label{eq:unweighted}
 \M_{2k}(\one;q,x)\ll_k x^k H_q(x)^{(k-1)^2}
 \qquad(2\le x\le q).
\end{equation}
The matching unconditional lower bound for \(2\le x\le q/2\) is due
to Szab\'o \cite[Theorem~1]{SzaboLower}. Note that the dependence on
length changes at \(\sqrt q\), and the upper bound is \(O_k(x^k)\) for
\(x\asymp q\).

We ask which multiplicative weights preserve \eqref{eq:unweighted}.
Such a bound cannot hold for arbitrary weights: if \(f(n)=\overline{\xi(n)}\)
for \(n<q\), where \(\xi\ne\chi_0\), the character \(\chi=\xi\)
contributes \(\lfloor x\rfloor^{2k}/(q-1)\) to \eqref{eq:moment}
for \(x<q\). We instead compare \(f\) with a character of fixed
conductor twisted by a power of \(n\).

Fix a primitive Dirichlet character \(\psi\) of conductor \(r\) and a
real number \(\tau\). The choice \(r=1,\ \psi=\one\) is included.
Let \(b(n)=\psi(n)n^{i\tau}\). For a multiplicative function \(f\)
with \(f(1)=1\) and \(|f(n)|\le1\), define, for \(\beta\ge0\),
\begin{equation}\label{eq:local-condition}
 \D_\beta(f;b)=\sum_{p\nmid r}\wgt(p)^\beta
 \left(\frac{|f(p)-b(p)|}{\sqrt p}
       +\frac{|f(p^2)-b(p)f(p)|}{p}\right).
\end{equation}
All sums indexed by \(p\) run over primes.

\begin{theorem}\label{thm:main}
Assume GRH and fix a real \(k>2\). If \(\D_a(f;b)<\infty\), then
uniformly for odd primes \(q\nmid r\) and \(2\le x\le q\),
\begin{equation}\label{eq:target}
 \M_{2k}(f;q,x)\ll_{k,r,\tau,\D_a(f;b)}
 x^k H_q(x)^{(k-1)^2}.
\end{equation}
If only \(\D_0(f;b)<\infty\) is assumed, the same estimate holds for
\(2\le x\le q^{1-\varepsilon}\), for each fixed \(0<\varepsilon<1\),
with implied constant depending on \(k,r,\tau,\D_0(f;b),\varepsilon\).
\end{theorem}

Only GRH for Dirichlet \(L\)-functions modulo \(rq\) is needed.
The logarithmic exponent is sharp for this class, as is seen by taking
\(f=b=\one\).

\begin{corollary}\label{cor:complete}
For a completely multiplicative \(f\) with \(|f(n)|\le1\), the
full-range conclusion of Theorem~\ref{thm:main} holds under GRH if
\begin{equation}\label{eq:prime-only}
 \sum_{p\nmid r}\frac{|f(p)-\psi(p)p^{i\tau}|}{\sqrt p}
                    (1+\log p)^a<\infty.
\end{equation}
For \(2\le x\le q^{1-\varepsilon}\) the factor \((1+\log p)^a\)
may be omitted.
\end{corollary}

\begin{corollary}\label{cor:cubes}
Suppose that \(f\) is multiplicative, \(|f(n)|\le1\), and
\[
 f(p)=b(p),\qquad f(p^2)=b(p)^2\qquad (p\nmid r).
\]
Then \eqref{eq:target} holds under GRH with implied constant depending
only on \(k,r,\tau\). This is uniform in all choices of \(f(p^\nu)\) for
\(\nu\ge3\) and of \(f(p^\nu)\) for \(p\mid r,\ \nu\ge1\), subject to
the given bound on their moduli.
\end{corollary}

We now turn to zeta sums. In \eqref{eq:zdef} we take \(r=1\) and
\(b(n)=n^{i\tau}\), so that
\(\D_\beta(f;b)\) in \eqref{eq:local-condition} runs over all primes.
Gao \cite[Theorem~1.1]{Gao} proved under the Riemann Hypothesis for
\(\zeta(s)\) (RH) that for fixed real \(k>2\) and \(0<\eta<1\),
\begin{equation}\label{eq:gao}
 \Zmom_{2k}(\one;T,x)\ll_{k,\eta} x^k(\log T)^{(k-1)^2}
 \qquad (2\le x\le(1-\eta)T).
\end{equation}
The logarithm in \eqref{eq:gao} is comparable to \(H_T(x)\) when both
\(x\) and \(T/x\) exceed fixed powers of \(T\). For integer \(k\)
we treat the two ends of the range by mean values of short products
and of the dual sum supplied by the functional equation.

\begin{theorem}\label{thm:z}
Assume RH. Let \(k\ge3\) be an integer, \(b(n)=n^{i\tau}\) with
\(\tau\in\R\) fixed, and let \(f\) be multiplicative with \(f(1)=1\)
and \(|f(n)|\le1\). If \(\D_a(f;b)<\infty\), then uniformly for
\(T\ge3\) and \(2\le x\le T\),
\begin{equation}\label{eq:zsharp}
 \Zmom_{2k}(f;T,x)\ll_{k,\tau,\D_a(f;b)}
      x^k H_T(x)^{(k-1)^2}.
\end{equation}
For \(2\le x\le T^{1-\varepsilon}\), with \(0<\varepsilon<1\)
fixed, one may replace \(\D_a(f;b)\) by \(\D_0(f;b)\) in both the
hypothesis and the implied constant, allowing dependence on \(\varepsilon\).
\end{theorem}

\begin{theorem}\label{thm:zreal}
Assume RH and retain \(b(n)=n^{i\tau}\) and \(f\) as above.
For every fixed real \(k>2\), the condition \(\D_0(f;b)<\infty\)
implies that
\begin{equation}\label{eq:zreal}
 \Zmom_{2k}(f;T,x)\ll_{k,\tau,\D_0(f;b)}
             x^k(\log T)^{(k-1)^2}\qquad (2\le x\le T).
\end{equation}
For \(T^\delta\le x\le T^{1-\delta}\), with \(0<\delta<\tfrac12\)
fixed, \(H_T(x)\) may replace \(\log T\), with an additional dependence
on \(\delta\).
\end{theorem}

Corollaries~\ref{cor:complete} and \ref{cor:cubes} have analogues
for both zeta-sum theorems, with \(r=1\). Extending the model to
nonprincipal \(\psi\) in this family would require a corresponding
moment estimate for a fixed Dirichlet character twist.

We next consider unconditional lower bounds in a common range of
lengths for both families. For the unweighted zeta sum, Dong, Wang and
Zhang \cite[Theorem~1.1]{DWZ} proved this for real \(k>2\) and
\(2\le x\le\sqrt T\). We use their estimates for the random
multiplicative model and keep track of the sizes of the rational
frequencies after twisting.

\begin{theorem}\label{thm:lower-real}
Let \(k>2\) be real, fix \(0<\theta<2500k/(2500k+1)\), and let
\(g\) be completely multiplicative with \(|g(p)|=1\) at every prime.
For sufficiently large primes \(q\) and sufficiently large \(T\),
\begin{align}
 \M_{2k}(g;q,x)&\gg_{k,\theta} x^k(\log(2x))^{(k-1)^2}
                   &&(2\le x\le q^\theta),\label{eq:lowcharacter}\\
 \Zmom_{2k}(g;T,x)&\gg_{k,\theta} x^k(\log(2x))^{(k-1)^2}
                   &&(2\le x\le T^\theta).\label{eq:lowzeta}
\end{align}
The bounds are uniform over \(g\). In particular one may take
\(\theta=3/4\) for every \(k>2\).
\end{theorem}

Since \(H_Q(x)\asymp_\theta\log(2x)\) for \(x\le Q^\theta\),
these lower bounds match Theorems~\ref{thm:main} and \ref{thm:z}
under their respective hypotheses, and Theorem~\ref{thm:zreal} in
fixed intermediate power ranges.

\begin{theorem}\label{thm:lower-integer}
Let \(k\ge2\) be an integer. Suppose that \(f\) is multiplicative,
\(f(1)=1\), \(|f(n)|\le1\), and
\begin{equation}\label{eq:defect}
 \sum_p\frac{1-|f(p)|^2}{p}<\infty .
\end{equation}
There is an absolute constant \(c>0\) such that
\begin{align*}
 \M_{2k}(f;q,x)&\asymp_{k,f} x^k(\log(2x))^{(k-1)^2}
                    &&(2\le x,\ x^k<q),\\
 \Zmom_{2k}(f;T,x)&\asymp_{k,f} x^k(\log(2x))^{(k-1)^2}
                    &&(2\le x,\ x^k\le cT).
\end{align*}
Both estimates are unconditional. If \(|f(p)|=1\) for every prime,
the implied constants depend only on \(k\), uniformly over all allowed
values at higher prime powers.
\end{theorem}

Condition \eqref{eq:defect} holds for the weights in
Theorem~\ref{thm:main}, since \(1-|f(p)|^2\le2|f(p)-b(p)|\) for
\(p\nmid r\).

The following counterexamples show that the upper bounds cannot hold
for all completely multiplicative weights, even if the weight is fixed.
\begin{proposition}\label{prop:fixed}
There exist a single completely multiplicative function
\(F:\N\to\{-1,1\}\) and a sequence of increasing primes \(q_j\) such
that, with \(x_j=\lfloor\sqrt{q_j}\rfloor\), one has
\begin{equation}\label{eq:lower-counter}
 \M_{2k}(F;q_j,x_j)\ge \frac{x_j^{2k}}{q_j-1}
 \qquad (k>0).
\end{equation}
For every fixed \(k>2\), the ratio of this lower bound to
\(x_j^k H_{q_j}(x_j)^{(k-1)^2}\) tends to infinity.
\end{proposition}

\begin{proposition}\label{prop:zfixed}
There exist a completely multiplicative \(G:\N\to\C\) with
\(|G(n)|=1\) and a sequence \(T_j\to\infty\) such that, for
\(X_j=\lfloor\sqrt{T_j}\rfloor\) and every fixed \(k>0\),
\[
 \Zmom_{2k}(G;T_j,X_j)\gg_k\frac{X_j^{2k}}{T_j}.
\]
Thus for \(k>2\) the right-hand side of \eqref{eq:zsharp} fails to
bound the moment even with a constant depending on this fixed \(G\).
\end{proposition}

Finally, we consider quadratic character sums. For \(X\ge3\) write
\(\sum_{X<d\le2X}^{*}\) for a sum over positive
fundamental discriminants and \(\chi_d(n)=(\frac{d}{n})\) for the
Kronecker symbol. In this family the logarithmic exponent of the
\(2k\)-th moment changes from \((k-1)^2\) to \(k(2k-1)\).
Munsch and Toma \cite[Theorems~1, 2 and 4]{MT} obtain an unweighted
lower bound, a short-length asymptotic, and a GRH upper bound with a
smooth cutoff, respectively. We adapt their mixed-moment argument to
a sharp cutoff and multiplicative coefficients.

\begin{theorem}\label{thm:quadratic}
Let \(k\ge1\) be an integer and \(0<\varepsilon<2/3\). Suppose that
\(f\) is multiplicative, \(f(1)=1\), \(|f(n)|\le1\), and
\[
 f(p)\in\{-1,1\},\qquad f(p^2)=1\qquad\text{for every prime }p .
\]
Uniformly over these weights and for large \(X\),
\begin{equation}\label{eq:quad-lower}
 \frac1X\sum_{X<d\le2X}^{*}
 \left|\sum_{n\le x}f(n)\chi_d(n)\right|^{2k}
 \gg_{k,\varepsilon} x^k(\log(2x))^{k(2k-1)}
 \qquad (2\le x\le X^{2/3-\varepsilon}).
\end{equation}
Under GRH the upper endpoint in \eqref{eq:quad-lower} can be
replaced by \(X^{1-\varepsilon}\). In the shorter range
\(2\le x\le X^{1/(3k)}\), one has unconditionally
\begin{equation}\label{eq:quad-order}
 \frac1X\sum_{X<d\le2X}^{*}
 \left|\sum_{n\le x}f(n)\chi_d(n)\right|^{2k}
 \asymp_k x^k(\log(2x))^{k(2k-1)}.
\end{equation}
The upper bound in \eqref{eq:quad-order} holds for all sequences of
coefficients of modulus at most one.
\end{theorem}

The theorem applies to the Liouville function \(\lambda(n)\) and
is uniform in the values of \(f(p^\nu)\) for \(\nu\ge3\).
Section~\ref{sec:quadratic} also treats averaging
over prime moduli for completely multiplicative signs, proves a
smoothed upper bound for weights close to \(n^{i\tau}\), and constructs
a complex unimodular obstruction to \eqref{eq:quad-lower}.

\section{Upper bounds for character sums}

Let \(\X^*(Q)\) be the set of primitive characters modulo \(Q\), and
write \(\varphi\) for Euler's totient function. We use the following
input in its general-modulus form.

\begin{lemma}[{\cite[Theorem~3]{SzaboUpper}}]\label{lem:szabo}
Assume GRH. For \(k>2\), \(Q\ge2\), and \(1\le y\le Q\),
\[
 \frac{1}{\varphi(Q)}\sum_{\eta\in\X^*(Q)}
 \left|\sum_{n\le y}\eta(n)\right|^{2k}
 \ll_k y^k H_Q(y)^{(k-1)^2}.
\]
\end{lemma}

The range \(1\le y<2\) follows by inspection, and bounded \(Q\) may be
absorbed into the constant. For functions \(A\) of a character put
\[
 \normq{A}=
 \left(\frac{1}{q-1}\sum_{\substack{\chi\bmod q\\\chi\ne\chi_0}}
 |A(\chi)|^{2k}\right)^{1/(2k)}.
\]
For \(1\le u\le y\le q\) we shall use
\begin{equation}\label{eq:H}
 H_q(u)\le H_q(y)+\log(y/u).
\end{equation}
Indeed, \(H_q(e^v)=\log 2+\min\{v,\log q-v\}\) is \(1\)-Lipschitz
in \(v\).

\begin{lemma}\label{lem:fixed-twist}
Under GRH, for \(q\nmid r\) prime and \(1\le y\le q\),
\begin{equation}\label{eq:twisted}
 \normq{\sum_{n\le y} b(n)\chi(n)}
 \ll_{k,r}(1+|\tau|)\sqrt y\,H_q(y)^a .
\end{equation}
\end{lemma}

\begin{proof}
Every nonprincipal \(\chi\bmod q\) is primitive. As \((q,r)=1\),
the Chinese remainder theorem identifies \(\psi\chi\) with the product
of its two primitive local components. It therefore has conductor
\(rq\), and distinct \(\chi\) give distinct characters modulo \(rq\).
Writing \(A_\chi(u)=\sum_{n\le u}\psi(n)\chi(n)\), we obtain
\begin{align*}
 \normq{A_\chi(u)}^{2k}
 &\le \frac{\varphi(rq)}{q-1}\frac{1}{\varphi(rq)}
 \sum_{\eta\in\X^*(rq)}
 \left|\sum_{n\le u}\eta(n)\right|^{2k}\\
 &\ll_k \varphi(r)\,u^k H_{rq}(u)^{(k-1)^2}.
\end{align*}
Since \(H_{rq}(u)\le H_q(u)+\log r\) and \(H_q(u)\ge\log 2\),
we have \(\normq{A_\chi(u)}\ll_{k,r}\sqrt u\,H_q(u)^a\).

Partial summation gives
\[
 \sum_{n\le y}b(n)\chi(n)
 =y^{i\tau}A_\chi(y)-i\tau\int_1^y A_\chi(u)u^{i\tau-1}\,du.
\]
By Minkowski's inequality and \eqref{eq:H}, the norm of the integral is
at most a constant depending on \(k,r\) times
\begin{align*}
 \int_1^y u^{-1/2}H_q(u)^a\,du
 &\le \sqrt y \int_0^{\log y} e^{-v/2}(H_q(y)+v)^a\,dv\\
 &\ll_k \sqrt y\, H_q(y)^a ,
\end{align*}
where \(v=\log(y/u)\). This proves \eqref{eq:twisted}.
\end{proof}

We now pass from the model weight \(b\) to \(f\).

Let \(*\) denote Dirichlet convolution and \(\mu\) the M\"obius
function. Since \(b\) is completely multiplicative, its Dirichlet inverse is
\(\mu b\). Set
\[
 h=f*(\mu b),\qquad f=b*h,\qquad
 \B_\beta(h)=\sum_{d\ge1}\frac{|h(d)|}{\sqrt d}\wgt(d)^\beta .
\]

\begin{lemma}\label{lem:local}
For every \(\beta\ge0\),
\[
 \B_\beta(h)\ll_{\beta,r}
 \exp\!\big(C_\beta\,\D_\beta(f;b)\big)
\]
for some \(C_\beta>0\), whenever the sum in \eqref{eq:local-condition}
is finite.
\end{lemma}

\begin{proof}
The prime-power coefficients satisfy
\begin{equation}\label{eq:prime-powers}
 h(p^\nu)=f(p^\nu)-b(p)f(p^{\nu-1})\qquad(\nu\ge1).
\end{equation}
The inequality \(\wgt(mn)\le\wgt(m)\wgt(n)\) and multiplicativity of
\(h\) imply, by finite Euler products followed by monotone convergence,
\begin{equation}\label{eq:Euler}
 \B_\beta(h)\le \prod_p\left(1+
 \sum_{\nu\ge1}\frac{|h(p^\nu)|}{p^{\nu/2}}\wgt(p^\nu)^\beta
 \right).
\end{equation}
For \(p\nmid r\) the terms with \(\nu=1,2\) are bounded by the
corresponding summand of \eqref{eq:local-condition} times \(2^\beta\).
For \(\nu\ge3\), \(|h(p^\nu)|\le2\) and
\(\wgt(p^\nu)\le\nu\wgt(p)\). Thus
\[
 \sum_{\nu\ge3}\frac{|h(p^\nu)|}{p^{\nu/2}}\wgt(p^\nu)^\beta
 \ll_\beta \frac{\wgt(p)^\beta}{p^{3/2}},
\]
since \(\sum_{j\ge0}(j+3)^\beta 2^{-j/2}<\infty\). This bound is
summable over \(p\). For each \(p\mid r\), \eqref{eq:prime-powers}
gives \(h(p^\nu)=f(p^\nu)\), so its entire local series converges
uniformly in \(f\). Applying \(1+v\le e^v\) in \eqref{eq:Euler}
proves the lemma.
\end{proof}

\begin{proof}[Proof of Theorem~\ref{thm:main}]
For \(2\le x\le q\) the convolution identity gives exactly
\[
 \sum_{n\le x}f(n)\chi(n)
 =\sum_{d\le x}h(d)\chi(d)
       \sum_{m\le x/d}b(m)\chi(m).
\]
Using Minkowski's inequality, \(|\chi(d)|\le1\) and
Lemma~\ref{lem:fixed-twist}, we deduce
\begin{equation}\label{eq:transfer}
 \M_{2k}(f;q,x)^{1/(2k)}
 \ll_{k,r}(1+|\tau|)\sqrt x
 \sum_{d\le x}\frac{|h(d)|}{\sqrt d}H_q(x/d)^a.
\end{equation}
By \eqref{eq:H} and \(H_q(x)\ge\log2\),
\[
 H_q(x/d)\le H_q(x)+\log d\ll H_q(x)\wgt(d).
\]
The sum in \eqref{eq:transfer} is therefore
\(\ll_k H_q(x)^a\B_a(h)\). Lemma~\ref{lem:local} and
\(2ka=(k-1)^2\) now give \eqref{eq:target}.

Suppose next that \(x\le q^{1-\varepsilon}\). When \(x\le\sqrt q\),
\(H_q(x/d)\le H_q(x)\) for all \(d\le x\). When
\(\sqrt q<x\le q^{1-\varepsilon}\),
\[
 H_q(x/d)\le\log(2\sqrt q),\qquad
 H_q(x)=\log(2q/x)\ge\log 2+\varepsilon\log q .
\]
In either case \(H_q(x/d)\ll_\varepsilon H_q(x)\). We may thus use
\(\B_0(h)\) in \eqref{eq:transfer}. A second application of
Lemma~\ref{lem:local} finishes the proof.
\end{proof}

\begin{proof}[Proofs of Corollaries~\ref{cor:complete} and \ref{cor:cubes}]
If \(f\) is completely multiplicative then
\[
 |f(p^2)-b(p)f(p)|=|f(p)|\,|f(p)-b(p)|\le|f(p)-b(p)|.
\]
Thus the prime-square term in \eqref{eq:local-condition} is
dominated by the prime term, for \(\beta=a\) and for \(\beta=0\).
Under the hypotheses of Corollary~\ref{cor:cubes}, both terms vanish at
every \(p\nmid r\). The two conclusions follow from Theorem~\ref{thm:main}.
\end{proof}

\section{Upper bounds for zeta sums}\label{sec:unweighted}

Put \(S(t,x)=\sum_{n\le x}n^{-it}\) and
\[
 \normT{A}=\left(\frac1T\int_T^{2T}|A(t)|^{2k}\,dt\right)^{1/(2k)}.
\]
Then \(\normT{S(t,x)}^{2k}=\Zmom_{2k}(\one;T,x)\). For integer
\(k\ge2\), let \(E_k(z)\) count the solutions of
\(\prod_{i=1}^k m_i=\prod_{i=1}^k n_i\) in positive integers
\(m_i,n_i\le z\). We use the estimate
\begin{equation}\label{eq:energy}
 E_k(z)\ll_k z^k(\log(2z))^{(k-1)^2} \qquad(z\ge1),
\end{equation}
which follows from Heap and Lindqvist
\cite[Theorem~1 at \(\sigma=0\)]{HeapLindqvist} by averaging
independent unit-circle phases at the primes.

For short sums and any coefficients \(|c(n)|\le1\), write
\[
 \left(\sum_{n\le x}c(n)n^{-it}\right)^k=\sum_{u\le x^k} A_u u^{-it}.
\]
By expansion, \(\sum_u|A_u|^2\le E_k(x)\). The mean-value theorem
of Montgomery and Vaughan \cite{MV} therefore gives
\begin{equation}\label{eq:zshort}
 \Zmom_{2k}(c;T,x)
 \ll \left(1+\frac{x^k}{T}\right)E_k(x)
 \ll_k x^k(\log(2x))^{(k-1)^2}\qquad(x^k\le T).
\end{equation}
This estimate is unconditional and holds for every integer \(k\ge2\).

The classical approximate functional equation
\cite[Theorem~12.1]{Iwaniec} has a cutoff at \(t/(2\pi x)\).
The following bound keeps this dependence inside the integral.

\begin{lemma}\label{lem:block}
Let \(k\ge2\) be an integer, \(N\ge1\), \(N<U\le2N\), and \(x>0\).
For \(T\ge3\),
\begin{equation}\label{eq:block}
 \normT{\sum_{\substack{N<m\le U\\m>t/(2\pi x)}}m^{-1+it}}
 \ll_k \frac{(\log(2N))^a}{\sqrt N}
    \left(1+\frac{N^k\log(2N)}{T}\right)^{1/(2k)}.
\end{equation}
\end{lemma}

\begin{proof}
Let \(r_N(u)\) count the factorizations \(u=m_1\cdots m_k\) with
\(N<m_j\le U\). On expanding the \(2k\)-th power, a pair of tuples
with products \(u=\prod m_i\) and \(v=\prod n_i\) contributes
\[
 \frac{1}{uv}\frac1T\int_I e^{it\log(u/v)}\,dt,\qquad
 I=[T,2T]\cap(-\infty,2\pi x\min_i\{m_i,n_i\}).
\]
The interval \(I\) can vary even with \(u,v\) fixed. For \(u=v\)
the normalized integral has modulus at most one. For \(u\ne v\)
it is bounded, uniformly in \(I\), by
\[
 \frac{2}{T|\log(u/v)|}
 \le\frac{2(2N)^k}{T|u-v|}.
\]
Since \(u,v>N^k\), the left side of \eqref{eq:block} raised to \(2k\)
is consequently at most
\[
 N^{-2k}\left(\sum_u r_N(u)^2+
 \frac{2(2N)^k}{T}\sum_{u\ne v}
 \frac{r_N(u)r_N(v)}{|u-v|}\right).
\]
Use \(2r_N(u)r_N(v)\le r_N(u)^2+r_N(v)^2\) and
\(\sum_{1\le j\le(2N)^k} j^{-1}\ll_k\log(2N)\). Now
\(\sum r_N(u)^2\le E_k(2N)\), so \eqref{eq:energy} proves the claim.
\end{proof}

\begin{proposition}\label{prop:zunweighted}
Under RH, for every integer \(k\ge3\),
\begin{equation}\label{eq:zunweighted}
 \normT{S(t,x)}\ll_k \sqrt x\,H_T(x)^a \qquad(1\le x\le T).
\end{equation}
The estimate is unconditional in the ranges \(x^k\le T\) and
\(T/x\le T^{1/(2k)}\).
\end{proposition}

\begin{proof}
Bounded \(T\) can be absorbed into the constant. Put
\(\delta=1/(2k)\). For \(x\le T^\delta\) use \eqref{eq:zshort}.
If \(T^\delta\le x\le T^{1-\delta}\), then \(H_T(x)\gg_k\log T\)
and \(x\le T/2\) for sufficiently large \(T\).
Equation \eqref{eq:gao}, with \(\eta=\tfrac12\), proves
\eqref{eq:zunweighted} in this range. More generally,
\eqref{eq:zshort} gives the asserted unconditional range
\(x^k\le T\), since \(x\le\sqrt T\) there.

It remains to treat \(Y=T/x\le T^\delta\).
First assume \(x\le T/(2\pi)\), so that \(y=t/(2\pi x)\ge1\) for
\(T\le t\le2T\). Write \(\zeta(s)=\chi_\zeta(s)\zeta(1-s)\) for
the functional equation. By Stirling's formula
\(|\chi_\zeta(it)|\asymp\sqrt T\). Subtracting the approximate
functional equation at \(s=it\) from the exact one gives
\begin{equation}\label{eq:zetatail}
 S(t,x)=\chi_\zeta(it)\left(\zeta(1-it)-
                \sum_{m\le y}m^{-1+it}\right)
              + O\!\left(1+\frac{\sqrt T}{Y}\right).
\end{equation}
Take \(M=\lceil T^2\rceil\). Euler summation for \(s=1-it\) gives
\[
 \zeta(s)=\sum_{m\le M}m^{-s}+\frac{M^{1-s}}{s-1}
             +O\!\left(\frac{1+|s|}{M}\right)
          =\sum_{m\le M}m^{-1+it}+O(T^{-1}).
\]
The expression in parentheses in \eqref{eq:zetatail} is therefore
\(\sum_{y<m\le M}m^{-1+it}+O(T^{-1})\).

Divide \(1<m\le M\) into the fixed intervals
\((N,\min\{2N,M\}]\), \(N=2^j\), \(j\ge0\).
A nonempty block has \(N>Y/(4\pi)\). By Lemma~\ref{lem:block}
its norm is
\[
 \ll_k N^{-1/2}(\log(2N))^a+
 T^{-1/(2k)}(\log(2N))^{a+1/(2k)}.
\]
Minkowski's inequality and summation over these blocks give
\begin{align}
 \normT{\sum_{y<m\le M}m^{-1+it}}
 &\ll_k Y^{-1/2}(\log(2Y))^a
       + T^{-1/(2k)}(\log(2T))^{1+a+1/(2k)}\notag\\
 &\ll_k Y^{-1/2}(\log(2Y))^a .                         \label{eq:tailsum}
\end{align}
For the first term, sum \(2^{-j/2}(1+j)^a\) after factoring out
the contribution of the first block. The second term is
\(O_k(T^{-1/(4k)})\), and \(Y^{-1/2}\ge T^{-1/(4k)}\).
Since \(1+\sqrt T/Y\ll\sqrt{T/Y}\), \eqref{eq:zetatail}
and \eqref{eq:tailsum} yield
\(\normT{S(t,x)}\ll_k\sqrt x\,(\log(2T/x))^a\).

Finally put \(x_0=T/(2\pi)\) and suppose \(x_0<x\le T\).
For \(F(u)=-t\log u/(2\pi)\) one has \(F''(u)\asymp T^{-1}\)
on \([x_0,T]\), uniformly for \(T\le t\le2T\).
The second derivative estimate of van der Corput \cite[Ch.~2]{GK}
gives, pointwise in \(t\),
\begin{equation}\label{eq:vdc}
 |S(t,x)-S(t,x_0)|\ll(x-x_0)T^{-1/2}+\sqrt T\ll\sqrt T .
\end{equation}
At \(x_0\) the preceding argument gives
\(\normT{S(t,x_0)}\ll_k\sqrt T\), since \(T/x_0=2\pi\).
Here \(x\asymp T\) and \(H_T(x)\asymp1\), which finishes the proof.
\end{proof}

We now apply the preceding proposition to the weighted sums.

\begin{proof}[Proof of Theorem~\ref{thm:z}]
Let \(b(n)=n^{i\tau}\) and \(h=f*(\mu b)\) as in
Lemma~\ref{lem:local} with \(r=1\). Partial summation, now at a
fixed point \(t\) of the integrating interval, gives
\[
 B(t,u):=\sum_{m\le u} b(m)m^{-it}
 =u^{i\tau}S(t,u)-i\tau\int_1^u S(t,v)v^{i\tau-1}\,dv.
\]
By \eqref{eq:zunweighted} and the integral estimate in
Lemma~\ref{lem:fixed-twist} with \(H_T\) in place of \(H_q\), we have
\[
 \normT{B(t,u)}\ll_k(1+|\tau|)\sqrt u\,H_T(u)^a
 \qquad(1\le u\le T).
\]
Applying Minkowski's inequality to \(f=b*h\) yields
\begin{align*}
 \Zmom_{2k}(f;T,x)^{1/(2k)}
 &\le \sum_{d\le x}|h(d)|\,\normT{B(t,x/d)}\\
 &\ll_k (1+|\tau|)\sqrt x
   \sum_{d\le x}\frac{|h(d)|}{\sqrt d}H_T(x/d)^a.
\end{align*}
Since \(H_T(x/d)\le H_T(x)+\log d\), the last sum is
\(\ll_k H_T(x)^a\B_a(h)\). If \(x\le T^{1-\varepsilon}\),
then \(H_T(x/d)\ll_\varepsilon H_T(x)\) by the same two cases as
in the proof of Theorem~\ref{thm:main}. We may then use \(\B_0(h)\).
Lemma~\ref{lem:local} proves both assertions.
\end{proof}

\begin{proof}[Proof of Theorem~\ref{thm:zreal}]
For fixed real \(k>2\), \eqref{eq:gao} with \(\eta=\tfrac12\) yields
\[
 \normT{S(t,u)}\ll_k\sqrt u\,(\log T)^a
 \qquad (1\le u\le T/2),
\]
with \(u<2\) immediate. For \(T/2<u\le T\) use the second derivative
estimate on \([T/2,u]\), as in \eqref{eq:vdc}, to add
\(O(\sqrt T)=O(\sqrt u)\) to the norm at \(T/2\). The same bound
thus holds up to \(T\). The integral in the formula for \(B(t,u)\)
is controlled using \(\int_1^u v^{-1/2}\,dv\le2\sqrt u\).
The convolution step now yields
\[
 \Zmom_{2k}(f;T,x)^{1/(2k)}
 \ll_k(1+|\tau|)\,\sqrt x\,(\log T)^a\B_0(h).
\]
Apply Lemma~\ref{lem:local} with \(\beta=0\). If
\(T^\delta\le x\le T^{1-\delta}\), then \(H_T(x)\ge\delta\log T\).
This gives the stated length-dependent bound in that range.
\end{proof}

\section{Lower bounds}\label{sec:lower}

We first establish the lower bounds for real moments.
For a positive rational \(u\), write \(v_p(u)\) for its prime valuations.
Let \(X(p)\) be independent variables uniform on the unit circle and put
\(X(u)=\prod_p X(p)^{v_p(u)}\). Put \(g(a/b)=g(a)\overline{g(b)}\).
Rotation of each prime coordinate preserves the joint law of \((X(p))_p\).

Let \(P(z)=\sum_u a_u z(u)\) be a finite polynomial indexed by distinct
reduced fractions with numerators at most \(A\) and denominators at most
\(B\). Write \(P_g(z)=P(gz)\). In the continuous family take
\(z(u)=u^{-it}\), and in the character family take
\(z(a/b)=\chi(a)\overline{\chi(b)}\) when \(q\nmid ab\).
Write
\[
 \langle A\rangle_q=\frac1{q-1}
 \sum_{\substack{\chi\bmod q\\\chi\ne\chi_0}}A(\chi),\qquad
 \langle A\rangle_T=\frac1T\int_T^{2T}A(t)\,dt.
\]
With \(Q=q\) or \(T\), respectively, we have
\begin{equation}\label{eq:rational-transfer}
 \big\langle |P_g|^2\big\rangle_Q
 =\big(1+O(AB/Q)\big)\,\mathbb E|P(X)|^2,\qquad
 \mathbb E|P(X)|^2=\sum_u|a_u|^2 ,
\end{equation}
where in the character case we assume \(AB<q\). For the continuous
family, the frequencies \(\log u\) have spacing \(\gg1/(AB)\), by
cross multiplication. The separated-frequency mean-value theorem gives
\eqref{eq:rational-transfer} with these same coefficients
\cite[Lemma~2.1]{DWZ}. For the character family, congruence of two
fractions implies equality since their cross products are less than
\(q\). Orthogonality over all characters therefore gives exactly
\(\sum|a_u|^2\). The omitted principal character contributes at most
\[
 \frac{1}{q-1}\left|\sum_u a_u g(u)\right|^2
 \le\frac{AB}{q-1}\sum_u|a_u|^2 .
\]

\begin{proof}[Proof of Theorem~\ref{thm:lower-real}]
Write \(S_x(z)=\sum_{n\le x}z(n)\), \(s=k/(k-1)\), and take
\(y=x^{1/C_0(k)}\) as in \cite[Section~2]{DWZ}. We record the exact
inputs from that construction. Its nonnegative weight is
\(R(z)=\sum_\ell |F_\ell(z)|^2\), with
\[
 \mathbb E\{|S_x(X)|^2 R(X)\}\gg_k x(\log y)^{k^2-1}
\]
by \cite[(2.15)]{DWZ}. Each polynomial \(S_x F_\ell\) has numerator
and denominator bounded by \(xH,H\), respectively, with
\(H^2<x^{1/(2500k)}\) by \cite[(2.11) and its proof]{DWZ}.
For the denominator, the pointwise majorization in
\cite[(2.16)--(2.20)]{DWZ} gives a nonnegative sum of squared
polynomials dominating \(R(z)^s\) up to a constant depending on \(k\).
Each such polynomial has both numerator and denominator at most
\(G<x^{1/10}\), and the sum of the expectations of the majorants,
with their coefficients, is \(\ll_k (\log y)^{k^2+1}\)
by \cite[(2.20)--(2.21) and the ensuing summation]{DWZ}.
The majorization is pointwise in the unit phases \(z(p)\): the
dyadic cells are chosen from the sizes of the prime-block sums, then
their indicators are dropped in the sum of nonnegative majorants.

Apply these inequalities at \(gz\). The products in the numerator
are \((S_xF_\ell)_g\), since evaluation at \(gz\) respects both
multiplication and conjugation. The same substitution applies termwise
to the denominator majorants. Throughout the claimed range,
\[
 \frac{xH^2}{Q}\le Q^{\theta(1+1/(2500k))-1}=o(1),
 \qquad \frac{G^2}{Q}\le Q^{\theta/5-1}=o(1).
\]
Equation \eqref{eq:rational-transfer} therefore yields
\[
 \langle |(S_x)_g|^2 R_g\rangle_Q\gg_k x(\log y)^{k^2-1},
 \qquad \langle R_g^s\rangle_Q\ll_k(\log y)^{k^2+1}.
\]
H\"older's inequality gives
\[
 \langle |(S_x)_g|^{2k}\rangle_Q
 \ge \frac{\langle |(S_x)_g|^2R_g\rangle_Q^{\,k}}
           {\langle R_g^s\rangle_Q^{\,k-1}}
 \gg_k x^k(\log y)^{k(k^2-1)-(k-1)(k^2+1)}.
\]
The exponent is \((k-1)^2\), and \(\log y=(\log x)/C_0(k)\).
For bounded \(x\), apply \eqref{eq:rational-transfer} directly to
\(S_x\) and then use H\"older's inequality. This also treats the range
below the threshold for the construction in \cite{DWZ}.
\end{proof}

For integer moments we need a squarefree product estimate. Let \(d_{k,x}(u)\) count ordered factorizations \(u=n_1\cdots n_k\)
with \(n_i\le x\).

\begin{lemma}\label{lem:sfenergy}
Under \eqref{eq:defect} and the other hypotheses on \(f\) in
Theorem~\ref{thm:lower-integer},
\[
 \sum_{u\ {\rm squarefree}} |f(u)|^2 d_{k,x}(u)^2
 \gg_{k,f} x^k(\log(2x))^{(k-1)^2}.
\]
The implied constant depends only on \(k\) if \(|f(p)|=1\) for all \(p\).
\end{lemma}

\begin{proof}
Let \(L=\lfloor\log_2 x\rfloor-k\) where \(\log_2\) denotes the
base-two logarithm in this proof. We may assume \(L\) is large.
Consider integer \(k\)-by-\(k\) matrices \((e_{ij})\) having every
row and column sum equal to \(L\). Choose the top left
\((k-1)\)-by-\((k-1)\) entries independently in
\([L/k-L/(4k^3),L/k+L/(4k^3)]\).
The remaining entries are uniquely determined by the margins.
All entries lie between \(L/(2k)\) and \(2L/k\) and there are
\(\gg_k L^{(k-1)^2}\) choices.

For one such matrix, choose independent integers
\(a_{ij}\) uniformly from \([2^{e_{ij}},2^{e_{ij}+1})\) and
put \(U=\prod_{i,j}a_{ij}\), \(m=k^2\). Write \(v_p=|f(p)|^2\) and
let \(W_p\) take the values \(1,v_p,0\) according as the exponent
of \(p\) in \(U\) is \(0,1,\ge2\). For fixed \(P\), the Chinese
remainder theorem modulo \(\prod_{p\le P}p^2\) gives, uniformly in
the boxes as \(L\to\infty\),
\[
 \mathbb E\prod_{p\le P}W_p
   =\prod_{p\le P}(1-1/p)^m(1+m v_p/p)+o_{P,k}(1).
\]
Indeed the only allowed patterns at \(p\) have no divisible
coordinate, or precisely one coordinate of valuation one.
The displayed product tends to a positive limit by \eqref{eq:defect}.
For an integer uniform in \([D,2D)\), the probability of divisibility
by \(h\) is at most \(3/h\) (and is zero if \(h\ge2D\)).
Independence between different coordinates and a union bound give
\[
 \mathbb E(1-W_p)\ll_k p^{-2}+(1-v_p)/p.
\]
The first term accounts for one coordinate divisible by \(p^2\) or
two coordinates divisible by \(p\). Since
\(0\le\prod_{p\le P}W_p-\prod_pW_p\le\sum_{p>P}(1-W_p)\),
choose \(P\) fixed and then \(L\) large to obtain
\(\mathbb E\prod_pW_p\gg_{k,f}1\).
If all \(v_p=1\), these choices depend only on \(k\).

Every box contains exactly \(2^{kL}\asymp_k x^k\) matrices
\((a_{ij})\). When \(U\) is squarefree, the row products \(r_i\)
and column products \(c_j\) lie below \(2^{L+k}\le x\) and have
common product \(U\). Conversely \(a_{ij}=\gcd(r_i,c_j)\),
so distinct matrices, including those in different boxes, give
distinct ordered pairs of factorizations. Their weight is
\(\prod_pW_p=|f(U)|^2\) for squarefree \(U\), and zero otherwise.
Summing over the boxes proves the assertion. Bounded \(x\) follows
by retaining \(u=1\).
\end{proof}

\begin{proof}[Proof of Theorem~\ref{thm:lower-integer}]
Let \(A_u=\sum_{n_1\cdots n_k=u,\ n_i\le x}\prod_i f(n_i)\).
For squarefree \(u\), every such tuple is pairwise coprime, whence
\(A_u=f(u)d_{k,x}(u)\). By Lemma~\ref{lem:sfenergy} and
\eqref{eq:energy},
\[
 x^k(\log(2x))^{(k-1)^2}
 \ll_{k,f}\sum_u|A_u|^2\le E_k(x)\ll_k x^k(\log(2x))^{(k-1)^2}.
\]
If \(x^k<q\), character orthogonality gives exactly
\[
 \M_{2k}(f;q,x)=\sum_u|A_u|^2
 -\frac{1}{q-1}\left|\sum_{n\le x} f(n)\right|^{2k}.
\]
The term removed is \(O(x^k)\), absorbed for sufficiently large \(x\).
For bounded \(x\), putting \(X=\lfloor x\rfloor\), the second moment
is at least \((1-X/(q-1))\sum_{n\le X}|f(n)|^2\gg1\) by
Cauchy--Schwarz, so H\"older treats the remaining range.
For the continuous family the mean-value theorem \cite{MV} gives
\[
 \Zmom_{2k}(f;T,x)
   =\big(1+O(x^k/T)\big)\sum_u|A_u|^2 .
\]
Choose the absolute constant \(c\) so that the error in the
parentheses is at most \(1/2\).
\end{proof}

We conclude with some remarks on lower bounds for long sums.
For \(f=\one\) and nonprincipal \(\chi\), periodicity gives
\[
 \left|\sum_{n\le X}\chi(n)\right|
   =\left|\sum_{n\le q-1-X}\chi(n)\right| \qquad
        (0\le X\le q-1,\ X\in\mathbb Z).
\]
Thus \(\M_{2k}(\one;q,q-1)=0\), and at \(x=q-2\) the moment equals
\((q-2)/(q-1)\). A positive lower bound of order
\(x^k H_q(x)^{(k-1)^2}\) throughout \(2\le x\le q\) already fails
for this weight.

For a multiplicative \(f\) with \(f(1)=1\) and \(|f(n)|\le1\),
put \(h=f*\mu\) and suppose \(\B_a(h)<\infty\), where \(k>2\)
is real. Under GRH, for \(2\le x\le q/2\), we have
\[
 \M_{2k}(f;q,x)^{1/(2k)}\ge
 \sqrt x H_q(x)^a
 \left(c_k-C_k\sum_{d\ge2}\frac{|h(d)|(1+\log d)^a}{\sqrt d}\right)
\]
with \(c_k,C_k>0\) for all sufficiently large primes \(q\).
This follows from the reverse triangle inequality, Szab\'o's lower
bound \cite[Theorem~1]{SzaboLower} for the term \(d=1\), and the
bound \eqref{eq:transfer} with \(b=\one\) for the remaining terms. Thus a convolution
tail of size at most \(c_k/(2C_k)\) gives the matching lower bound
up to \(q/2\).

For the continuous family, even arbitrary coefficients of modulus
one satisfy a lower bound at lengths comparable to \(T\).

\begin{proposition}\label{prop:zbase}
Let \(|b_n|=1\), \(k\ge1\) real and \(2\le x\le T\). For all
sufficiently large \(T\), \(\Zmom_{2k}(b;T,x)\gg_k x^k\).
In particular this has order \(x^kH_T(x)^{(k-1)^2}\) as a lower
bound for \(\eta T\le x\le T\), with any fixed \(0<\eta<1\).
\end{proposition}

\begin{proof}
Fix a nonnegative smooth \(w\) supported in \((1,2)\) with integral
one. Its transform \(K(v)=\int w(s)e^{-isv}\,ds\) satisfies
\(|K(v)|\ll(1+|v|)^{-2}\).
Set \(N=\lfloor\min(x,\delta T)\rfloor\) with \(\delta>0\) a small
absolute constant and \(S_z(t)=\sum_{n\le z}b_n n^{-it}\).
In the smoothed scalar product of \(S_x\) and \(S_N\) the diagonal
is \(N\). For \(m\le N\), \(n\le2N\), \(n\ne m\), use
\(|\log(n/m)|\ge |n-m|/(2N)\); for \(n>2N\), use
\(\log(n/m)\ge\log2\). The total off-diagonal is bounded by
\[
 \sum_{m\le N}\sum_{\substack{n\le x\\n\ne m}}
 |K(T\log(n/m))|\ll N(N/T)^2+Nx/T^2.
\]
It is at most \(N/2\) after choosing \(\delta\) small and \(T\)
large. Define \(I_w(F)=T^{-1}\int w(t/T) F(t)\,dt\). The same
estimate gives \(I_w(|S_N|^2)\ll N\). Hence
\[
 \frac1T\int_T^{2T}|S_x(t)|^2\,dt
 \gg I_w(|S_x|^2)
 \ge\frac{|I_w(S_x\overline{S_N})|^2}{I_w(|S_N|^2)}
 \gg N\gg x .
\]
Monotonicity of the normalized moments proves the assertion.
\end{proof}

\section{Examples and counterexamples}

We first give some examples of admissible weights. Let \(\Omega_3(n)\) count the prime factors \(p\equiv3\pmod4\) of \(n\)
with multiplicity. For \(f(n)=(-1)^{\Omega_3(n)}\), take \(r=4\),
\(\tau=0\), and \(\psi=\chi_4\), the primitive character of conductor
\(4\). The sum in \eqref{eq:prime-only} vanishes. In particular,
\eqref{eq:target} holds for every odd prime \(q\), uniformly up to \(x=q\).

For a second example, define \(f_\alpha\) completely multiplicatively
by \(f_\alpha(p)=\exp(i p^{-\alpha})\) for all primes. With \(b=\one\)
and \(\alpha>\tfrac12\),
\[
 \sum_p\frac{|f_\alpha(p)-1|}{\sqrt p}\wgt(p)^a
 \le \sum_p\frac{\wgt(p)^a}{p^{\alpha+1/2}}<\infty.
\]
Both \eqref{eq:target} and \eqref{eq:zsharp} therefore apply, in
their respective moment ranges, although \(f_\alpha(p)\ne1\) at every
prime.

An example that is not completely multiplicative is
\(f(n)=(-1)^{\#\{p:\,p^3\mid n\}}\). Here \(f(p)=f(p^2)=1\)
and \(f(p^\nu)=-1\) for \(\nu\ge3\). Corollary~\ref{cor:cubes}
and Theorem~\ref{thm:z} apply with \(b=\one\); in particular, under RH,
\(\Zmom_6(f;T,x)\ll x^3 H_T(x)^4\) for \(2\le x\le T\).

We next prove the two counterexamples stated in the introduction.
\begin{proof}[Proof of Proposition~\ref{prop:fixed}]
Start with \(F(2)=1\) and \(X_0=2\). Suppose \(F(p)\in\{-1,1\}\)
has been prescribed for all primes \(p\le X_{j-1}\). For each odd
one of these primes choose a nonzero class \(c_p\bmod p\) such that
\(\bigl(\frac{c_p}{p}\bigr)=F(p)\). By the Chinese remainder theorem,
\[
 q\equiv1\pmod 8,\qquad
 q\equiv c_p\pmod p\quad (3\le p\le X_{j-1},\ p\text{ prime})
\]
define one reduced residue class modulo
\(8\prod_{3\le p\le X_{j-1}}p\), where the product is over primes.
Dirichlet's theorem on primes in arithmetic progressions supplies a
prime \(q_j>(X_{j-1}+2)^2\) in this class. Quadratic reciprocity and
the supplementary law at \(2\) give
\[
 \left(\frac{p}{q_j}\right)=F(p)\qquad(p\le X_{j-1}).
\]
Put \(X_j=\lfloor\sqrt{q_j}\rfloor\), and assign
\(F(p)=\bigl(\frac{p}{q_j}\bigr)\) at the primes
\(X_{j-1}<p\le X_j\). These assignments agree at every stage and
\(X_j\to\infty\). Complete multiplicativity now defines a single
function \(F\) on \(\N\).

For \(\chi_j(n)=\bigl(\frac{n}{q_j}\bigr)\) we have
\(F(n)\chi_j(n)=1\) throughout \(1\le n\le X_j\).
Keeping this nonprincipal character in \eqref{eq:moment} proves
\eqref{eq:lower-counter}. Since \(X_j\asymp\sqrt{q_j}\), the ratio
in the proposition is
\[
 \asymp_k \frac{q_j^{\,k/2-1}}{(\log q_j)^{(k-1)^2}},
\]
which tends to infinity for \(k>2\).
\end{proof}

\begin{proof}[Proof of Proposition~\ref{prop:zfixed}]
Start with \(X_0=2\) and \(G(2)=1\). Suppose that \(G(p)\) is fixed
at all primes \(p\le X_{j-1}\). The numbers \(\log p\) at these
primes are linearly independent over \(\mathbb Q\), by unique
factorization. Kronecker's approximation theorem for a continuous
one-parameter group therefore supplies arbitrarily large real \(s_j\)
such that
\begin{equation}\label{eq:oldprimes}
 \sum_{p\le X_{j-1}}\frac{|G(p)p^{-is_j}-1|}{p-1}\le\frac18 .
\end{equation}
Put \(T_j=2s_j/3\) and take \(s_j\) large enough that
\(X_j=\lfloor\sqrt{T_j}\rfloor>X_{j-1}+1\) and \(T_j\ge4\).
Prescribe \(G(p)=p^{is_j}\) for \(X_{j-1}<p\le X_j\).
This defines \(G\) on all primes, and hence on \(\N\) by complete
multiplicativity.

Let \(X=X_j\). By telescoping a product of factors of modulus one and
then summing the multiplicities of prime factors,
\[
 \sum_{n\le X}|G(n)n^{-is_j}-1|
 \le\sum_{p\le X}|G(p)p^{-is_j}-1|
       \sum_{\nu\ge1}\left\lfloor\frac{X}{p^\nu}\right\rfloor
 \le\frac X8
\]
by \eqref{eq:oldprimes}. For \(|v|\le\tfrac14\) it follows that
\[
 \left|X^{iv}\sum_{n\le X}G(n)n^{-i(s_j+v)}-X\right|
 \le\frac X8+|v|\sum_{n\le X}\log(X/n)\le\frac{3X}{8},
\]
since the logarithmic sum is at most
\(\int_0^X\log(X/u)\,du=X\). The whole interval
\([s_j-\tfrac14,s_j+\tfrac14]\) lies in \([T_j,2T_j]\).
Integrating there proves the lower bound. Its ratio to
\(X_j^kH_{T_j}(X_j)^{(k-1)^2}\) grows as a constant multiple of
\(T_j^{k/2-1}(\log T_j)^{-(k-1)^2}\) for \(k>2\).
\end{proof}

Even the unweighted zeta sum gives a different answer if the interval
reaches the origin. If \(2\le x\le T\) and \(0\le t\le1/\log x\),
then \(\Re(n^{-it})\ge\cos 1\) for \(n\le x\). Hence
\[
 \frac1T\int_0^T|S(t,x)|^{2k}\,dt
 \gg_k \frac{x^{2k}}{T\log x}.
\]
For \(x=\sqrt T\) and \(k>2\) this exceeds
\(x^kH_T(x)^{(k-1)^2}\) by a factor tending to infinity.
The dyadic interval in \eqref{eq:zdef} removes this contribution.

Finally, orthogonality gives a useful comparison for every
sequence \(c(n)\) with \(|c(n)|\le1\) and every integer \(k\ge1\).
Write \(X=\lfloor x\rfloor<q\). In the moment over \emph{all}
characters each tuple with
\(n_1\cdots n_k\equiv m_1\cdots m_k\pmod q\)
has a coefficient of modulus at most one. Taking absolute values in
this expansion and then subtracting the principal character gives
\begin{equation}\label{eq:comparison}
 \M_{2k}(c;q,x)
 \le \M_{2k}(\one;q,x)+
 \frac{X^{2k}-\left|\sum_{n\le X}c(n)\right|^{2k}}{q-1}.
\end{equation}
For integers \(k\ge3\), \eqref{eq:unweighted} yields under GRH
\[
 \M_{2k}(c;q,x)\ll_k x^k H_q(x)^{(k-1)^2}+\frac{x^{2k}}{q-1}.
\]
Proposition~\ref{prop:fixed} realizes the order of the second term
along a sequence of primes.

If \(X^k<q\), the congruences reduce to equalities. For integers
\(k\ge2\), \eqref{eq:energy} thus gives the unconditional bound
\[
 \M_{2k}(c;q,x)\ll_k x^k(\log(2x))^{(k-1)^2},
\]
as in the proof of Theorem~\ref{thm:lower-integer}.

\section{Quadratic character sums}\label{sec:quadratic}

\subsection{Proof of Theorem~\ref{thm:quadratic}}
Let \(k\ge1\) be an integer, write \(m=2k\) and \(r_m=\binom{m}{2}\),
and set \(s(p)=f(p)\), extending
\(s\) by complete multiplicativity. Then \(a_f(n)=s(n)f(n)\)
equals 1 on cubefree integers and satisfies \(|a_f(n)|\le1\).
For a nonsquare \(N\), the discriminant sum estimate in
\cite[Lemma~11]{MT}, applied at \(2X\) and \(X\), gives
\begin{equation}\label{eq:quad-off}
 \left|\sum_{X<d\le2X}^{*}\chi_d(N)\right|
 \ll \sqrt X\,N^{1/4}\log(2N).
\end{equation}
Under GRH the right-hand side is \(O_\delta(X^{1/2+\delta}N^\delta)\)
for each \(\delta>0\). We use only the nonsquare part of this estimate.

We first count tuples with square product. Let \(2\le y_i\le x\)
and \(V=\prod_{i=1}^m y_i\). Each tuple
\(n_i\le y_i\) with square product admits a representation
\begin{equation}\label{eq:quad-pairs}
 n_i=t_i^2\prod_{j\ne i} b_{ij},\qquad b_{ij}=b_{ji},\quad
 \prod_{j\ne i}b_{ij}\text{ squarefree}.
\end{equation}
Indeed, for each prime pair the indices having odd valuation, and
assign the prime to the variable corresponding to each pair.
For fixed edge variables \((b_{ij})_{i<j}\), the number of choices
for \((t_i)\) is at most \(\sqrt V/\prod_{i<j} b_{ij}\). Dropping
restrictions on the \(b_{ij}\) now gives
\begin{equation}\label{eq:quad-count}
 \#\{n_i\le y_i:\ \textstyle\prod_i n_i=\square\}
 \le\sqrt V\left(\sum_{b\le x}\frac1b\right)^{r_m} .
\end{equation}
Moreover, among these tuples the number with \(p^3\mid n_1\) at
some prime \(p>P\ge2\) is
\begin{equation}\label{eq:quad-bad}
 \ll_m \frac{\sqrt V}{P}(\log(2x))^{r_m} .
\end{equation}
In fact, in \eqref{eq:quad-pairs}, either \(p^2\mid t_1\), or both
\(p\mid t_1\) and \(p\mid b_{1j}\) for some \(j\).
The first event costs a factor \(p^{-2}\) in counting \(t_1\);
the second costs \(p^{-1}\) there and another \(p^{-1}\) in the
harmonic sum over \(b_{1j}\). Sum over \(p>P\).

We now estimate a mixed moment. Choose \(0<\eta<1\) sufficiently small in terms of \(m,\varepsilon\),
put \(z=x^\eta\), and take \(y_1=x\), \(y_2=\cdots=y_m=z\).
Fix a parameter \(P\ge3\) to be specified below, and write
\(K=\prod_{2<p\le P}p\). Restrict provisionally to discriminants
divisible by \(2K\), indicated by a prime on the starred sum.
For a nonsquare \(N\) the restricted sum still satisfies
\eqref{eq:quad-off} and its GRH counterpart, with constants also
depending on \(P\). This follows by inserting
\[
 \mathbf1_{2K\mid d}=\prod_{p\mid 2K}(1-\chi_d(p^2))
 =\sum_{h\mid 2K}\mu(h)\chi_d(h^2);
\]
every \(Nh^2\) remains nonsquare. Define
\[
 A_d=\sum_{n\le x}f(n)\chi_d(n),\qquad
 B_d=\sum_{n\le z}s(n)\chi_d(n).
\]
In the expansion of \(\sum^{*\prime} A_d B_d^{m-1}\), the
coefficient at a tuple of square product equals \(a_f(n_1)\), since
\(s(\prod n_i)=1\). The factor \(\chi_d(\prod n_i)\) is its
coprimality indicator. If it is nonzero, the restriction \(2K\mid d\)
precludes any prime \(p\le P\) in \(n_1\). Thus the contribution
of the terms where \(a_f(n_1)\) can differ from 1 has absolute value
at most
\[
 O_m\!\left(\frac{X}{K P}\sqrt V(\log(2x))^{r_m}\right)
\]
by \eqref{eq:quad-bad} and the trivial count of multiples of \(2K\).

We give a lower bound for the remaining positive terms with explicit
dependence on \(P\). Take \(d=8K\ell\), where
\(X/(8K)<\ell\le2X/(8K)\).
Independently choose dyadic intervals \([D_{ij},2D_{ij})\) for
the \(r_m\) variables \(b_{ij}\), with
\[
 x^{\eta/(8m)}\le D_{ij}\le x^{\eta/(4m)}.
\]
For each such choice set
\[
 U_i=\frac12\left(\frac{y_i}{\prod_{j\ne i}(2D_{ij})}\right)^{1/2},
 \qquad U_i\le t_i<2U_i .
\]
All side lengths tend to infinity with \(x,X\). Require the
\(h=1+m+r_m\) coordinates \(\ell,(t_i),(b_{ij})\) to be pairwise
coprime, squarefree, and coprime to every prime \(p\le P\).
Then \(d\) is a positive fundamental discriminant, being eight
times an odd squarefree number. The \(n_i\) in \eqref{eq:quad-pairs}
are cubefree, do not exceed \(y_i\), and are coprime to \(d\).
Moreover \(b_{ij}=\gcd(n_i,n_j)\) and the \(t_i\) are then uniquely
determined. The map to \((d,n_1,\ldots,n_m)\) is injective across
all choices of boxes.

For fixed \(P\) the proportion of admissible coordinate choices tends,
uniformly as the shortest side tends to infinity, to
\[
 \prod_{p\le P}(1-1/p)^h\prod_{p>P}(1-1/p)^h(1+h/p)
 \gg_h (\log(2P))^{-h}.
\]
For any fixed cutoff the density follows by the Chinese remainder
theorem. Beyond a cutoff \(L>P\), the chance that one coordinate is
divisible by \(p^2\) or two coordinates by \(p\) is \(O_h(p^{-2})\)
in the indicated intervals, because a random coordinate in
\([D,2D]\) has probability \(O(1/b)\) of divisibility by \(b\).
Summing over \(p>L\) proves the density formula, and Mertens'
product estimate gives its lower bound. The volume of each box is
\(\asymp_m (X/K)\sqrt V\) since the edge factors cancel.
There are \(\gg_{m,\eta}(\log(2x))^{r_m}\) choices of dyadic intervals.
The resulting positive contribution is at least
\[
 c_{m,\eta}\frac{X}{K}(\log(2P))^{-h}\sqrt V(\log(2x))^{r_m}.
\]
Choose \(P=P(m,\eta)\) so large that the preceding \(O_m(1/P)\)
loss is less than half this coefficient after cancelling \(X/K\).
This proves a lower bound \(\gg_{m,\eta}X\sqrt V(\log(2x))^{r_m}\)
for the real part of the square contribution.

The absolute contribution of nonsquares is
\(O_{m,P}(X^{1/2}V^{5/4}\log(2V))\) unconditionally and
\(O_{m,P,\delta}(X^{1/2+\delta}V^{1+\delta})\) under GRH.
Here \(V=x^{1+(m-1)\eta}\). Choose \(\eta\) so that
\[
 (2/3-\varepsilon)(1+(m-1)\eta)<2/3
\]
in the unconditional case, or
\((1-\varepsilon)(1+(m-1)\eta)<1\) under GRH, and then take
\(\delta\) small. In either case the error is \(o(X\sqrt V)\).
For the denominator, expansion, \eqref{eq:quad-count} with all
cutoffs equal to \(z\), and the same off-diagonal estimates with
\(z^m\le V\) give
\[
 \sum_{X<d\le2X}^{*}|B_d|^m\ll_{m,\eta}X z^{m/2}(\log(2x))^{r_m} .
\]
Since \(B_d\) is real, H\"older's inequality now yields
\[
 \sum_{X<d\le2X}^{*}|A_d|^m
 \ge \frac{\big|\sum^{*\prime}A_d B_d^{m-1}\big|^m}
           {(\sum^{*}|B_d|^m)^{m-1}}
 \gg_{m,\varepsilon} X x^{m/2}(\log(2x))^{r_m} .
\]
For \(x\) below any fixed threshold \(x_0\), restrict to discriminants
divisible by all primes up to \(x_0\), a set of positive density
as follows also from the construction \(d=8K\ell\). On this set
\(A_d=1\). This completes \eqref{eq:quad-lower}.

To prove the upper bound in \eqref{eq:quad-order}, expand the
\(2k\)-th absolute moment with arbitrary coefficients \(|c(n)|\le1\),
conjugating the last \(k\) factors.
By \eqref{eq:quad-count} and \eqref{eq:quad-off}, the normalized
moment is at most a constant depending on \(k\) times
\[
 x^{m/2}(\log(2x))^{r_m} + X^{-1/2}x^{5m/4}\log(2x).
\]
For \(x\le X^{2/(3m)}\) the second term is
\(O(x^{m/2}\log(2x))\). Since \(r\ge1\), combining this with
\eqref{eq:quad-lower} proves \eqref{eq:quad-order}.

\subsection{Further results and remarks}

For completely multiplicative signs one can compare directly with
the unweighted moment. All square contributions are identical, and
the difference of the normalized moments is
\(O_k(X^{-1/2}x^{5m/4}\log(2x))\). In particular their ratio tends
to one uniformly when \(2\le x\le X^{2/(3m)-\delta}\), for any
fixed \(0<\delta<2/(3m)\).

We also record a smoothed upper bound under GRH. Let \(W\in C_c^\infty((0,\infty))\) and let \(b(n)=n^{i\tau}\)
with fixed \(\tau\). For a multiplicative \(|f|\le1\) with
\(f(1)=1\) and \(\D_0(f;b)<\infty\), GRH gives
\begin{equation}\label{eq:quad-smooth}
 \frac1X\sum_{X<d\le2X}^{*}
 \left|\sum_{n\ge1} f(n)\chi_d(n)W(n/x)\right|^{2k}
 \ll_{k,W,\tau,\D_0} x^k(\log(2X))^{k(2k-1)}
 \qquad(2\le x\le X).
\end{equation}
Indeed \cite[Theorem~4 of the arXiv version]{MT} gives this upper bound for the unweighted
smoothed sum. Its statement for nonnegative test functions extends to
complex ones by decomposing the real and imaginary parts using a
nonnegative smooth majorant and applying Minkowski. Positivity of the
outer summands permits restriction to the dyadic discriminant interval.
Use \(f=b*h\) from Lemma~\ref{lem:local} and apply Minkowski to the
sum over \(j\) in this convolution. The inner sum has length \(x/j\)
and test function \(u^{i\tau}W(u)\), up to the scalar
\((x/j)^{i\tau}\). For bounded \(x/j\) in the support range the same
norm bound follows trivially, while \(j>C_W x\) gives an empty sum.
Taking \(2k\)-th roots and summing the estimates leaves the factor
\(\sum_j|h(j)|/\sqrt j\), finite by Lemma~\ref{lem:local}.

The restriction to signs in \eqref{eq:quad-lower} cannot be replaced
by arbitrary unimodular phases. Let \(g(p)\) be independent random phases uniform on the unit circle,
and extend \(g\) completely multiplicatively. For each fixed \(d\),
orthogonality of these phases forces equality of the two \(k\)-fold
products in the expansion of the expected \(2k\)-th absolute moment.
Their number is at most \(E_k(x)\) in \eqref{eq:energy}
(for \(k=1\) it is \(\lfloor x\rfloor\)). Consequently
\[
 \mathbb E\left[\frac1X\sum_{X<d\le2X}^{*}
        \left|\sum_{n\le x}g(n)\chi_d(n)\right|^{2k}\right]
  \ll_k x^k(\log(2x))^{(k-1)^2}.
\]
In fact one fixed phase function violates the quadratic-family lower
bound along a sequence. Put \(x_j=2^{2^j}\), \(X_j=x_j^{10}\).
Divide the averaged moment by \(x_j^k(\log(2x_j))^{k(2k-1)}\).
Its expectation is \(O_k(2^{-j(k^2+k-1)})\). The expected sum over
\(j\) is finite, so almost surely the normalized moments tend to zero.
Taking the countable intersection gives the same \(g\) for every
positive integer \(k\).

Even for signs, a uniform sharp upper bound can fail at longer lengths.
Let \(p_0\equiv1\pmod4\) be prime and \(X=3p_0/4\). Define
\(s(\ell)=(\frac{\ell}{p_0})\) for primes \(\ell\ne p_0\) and
\(s(p_0)=1\), extending completely multiplicatively. For
\(x<p_0\), the term \(d=p_0\) contributes \(\lfloor x\rfloor^{2k}/X\)
to the normalized moment. For \(x=X^\alpha\), \(1/k<\alpha<1\),
this exceeds \(x^k(\log(2x))^{k(2k-1)}\) by an unbounded factor.
Here the choice of \(s\) may depend on \(p_0\).

Finally, for completely multiplicative signs \(s\) there is also the following
Legendre-symbol mean. Let \(\mathcal P(X)=\pi(2X)-\pi(X)\).
Under GRH for Dirichlet \(L\)-functions and for fixed \(0<\varepsilon<1\),
\[
 \frac1{\mathcal P(X)}\sum_{X<p\le2X}
 \left|\sum_{n\le x}s(n)\left(\frac np\right)\right|^{2k}
 \gg_{k,\varepsilon}x^k(\log(2x))^{k(2k-1)}
 \qquad(2\le x\le X^{1-\varepsilon}).
\]
For \(2\le x\le(\log X)^A\), with fixed \(A>0\), the same lower
bound holds unconditionally with a constant allowed to depend on \(A\).

To see this, use \(A_p,B_p\) as in the mixed moment, both with the
weight \(s\). Since each coordinate \(n_i\) of the product \(N=\prod n_i\) in
either expansion is below \(p\), the square terms contribute 1 per
tuple and per prime. Their count is \(\asymp_{m,\eta}\sqrt V
(\log(2x))^{r_m}\), by \eqref{eq:quad-count} and the dyadic box
construction above with just \((t_i),(b_{ij})\). For nonsquare \(N\)
the symbol \((\frac Np)\) is induced from a nonprincipal quadratic
character of conductor at most \(4N\), with possible exceptional
primes only among the divisors of \(2N\). The GRH explicit formula
for prime sums \cite[Theorem~5.15]{IK} and partial summation give
\[
 \sum_{X<p\le2X}\left(\frac Np\right)
 \ll \sqrt X\,\log^2(4NX).
\]
Thus the off-diagonal costs \(O(\sqrt X\,V\log^2(4VX))\), which is
\(o(\mathcal P(X)\sqrt V)\) once \(V\le X^{1-\delta}\) with fixed
\(\delta>0\). For \(x\le(\log X)^A\), the Siegel--Walfisz theorem
gives \(O_{A,m,B}(X(\log X)^{-B})\) per nonsquare for arbitrary
fixed \(B\), and \(V\) is only a fixed power of \(\log X\).
The denominator estimate and H\"older now follow as above. For bounded
\(x\), the square terms in the second moment have weight 1 and include
all pairs \((n,n)\), and the nonsquare error is \(o(\mathcal P(X))\).
A fixed odd prime has only one nonprincipal quadratic character, so a
single fixed modulus does not furnish this averaging family. For
example, if \(p\equiv1\pmod4\), then
\(\sum_{n\le(p-1)/2}(\frac np)=0\), by evenness and cancellation
over a full period.


\begin{thebibliography}{99}
\bibitem{DWZ}
Z. Dong, W. Wang and H. Zhang,
\href{https://arxiv.org/abs/2506.09334v2}{\emph{Lower bounds for high
moments of zeta sums}}, arXiv:2506.09334v2 (2026).

\bibitem{Gao}
P. Gao, \href{https://doi.org/10.1016/j.jnt.2025.04.002}{\emph{Upper
bounds for moments of zeta sums}}, J. Number Theory \textbf{278}
(2026), 47--63.

\bibitem{GK}
S.~W. Graham and G. Kolesnik,
\emph{Van der Corput's Method of Exponential Sums},
London Math. Soc. Lecture Note Ser., vol.~126, Cambridge University
Press, Cambridge, 1991.

\bibitem{HeapLindqvist}
W.~P. Heap and S. Lindqvist,
\href{https://doi.org/10.1093/qmath/haw026}{\emph{Moments of random
multiplicative functions and truncated characteristic polynomials}},
Quart. J. Math. \textbf{67} (2016), 683--714.

\bibitem{Iwaniec}
H. Iwaniec, \href{https://doi.org/10.1090/ulect/062}{\emph{Lectures on the Riemann Zeta Function}},
University Lecture Series, vol.~62, American Mathematical Society,
Providence, RI, 2014.

\bibitem{IK}
H. Iwaniec and E. Kowalski, \emph{Analytic Number Theory},
Amer. Math. Soc. Colloq. Publ., vol.~53, AMS, Providence, RI, 2004.

\bibitem{MV}
H.~L. Montgomery and R.~C. Vaughan,
\href{https://doi.org/10.1112/jlms/s2-8.1.73}{\emph{Hilbert's inequality}},
J. Lond. Math. Soc. (2) \textbf{8} (1974), 73--82.

\bibitem{MT}
M. Munsch and Y. Toma,
\href{https://doi.org/10.1016/j.bulsci.2026.103806}{\emph{Bounds for
moments of quadratic character sums and theta functions}},
Bull. Sci. Math. \textbf{210} (2026), 103806.

\bibitem{SzaboUpper}
B. Szab\'o, \href{https://doi.org/10.1112/mtk.12242}{\emph{High moments of theta functions and character sums}},
Mathematika \textbf{70} (2024), no.~2, e12242.

\bibitem{SzaboLower}
B. Szab\'o, \emph{A lower bound on high moments of character sums},
preprint (2024). \href{https://arxiv.org/abs/2409.13436}{arXiv:2409.13436}.
\end{thebibliography}
\end{document}